\documentclass[a4paper,12pt]{amsart}

\usepackage{amssymb, amsmath, amsthm, mathrsfs, braket, xspace}
\usepackage[margin=1.0in,top=0.72in,bottom=0.72in]{geometry}
\numberwithin{equation}{section}
\usepackage[colorlinks=true]{hyperref}
\usepackage{aliascnt}
\usepackage{mathtools}
\usepackage{needspace}
\mathtoolsset{showonlyrefs=true}
\usepackage[all,2cell]{xy}
\objectmargin+{1mm}
\labelmargin+{0.8mm}
\SelectTips{cm}{12}
\usepackage{enumitem}
\setlist[enumerate]{itemsep=0pt,label=$({\rm \roman*})$, topsep=5pt}
\setlist[itemize]{itemsep=0pt, topsep=5pt, labelindent=\parindent, leftmargin=*}
\setlist[description]{itemsep=0pt, topsep=5pt, leftmargin=*}

\usepackage[T1]{fontenc}
\newtheorem{thm}{Theorem}[section]

\newaliascnt{prop}{thm}
\newtheorem{prop}[prop]{Proposition}
\aliascntresetthe{prop}

\newaliascnt{lem}{thm}
\newtheorem{lem}[lem]{Lemma}
\aliascntresetthe{lem}

\newaliascnt{cor}{thm}

\aliascntresetthe{cor}

\theoremstyle{remark}
\newaliascnt{rem}{thm}

\aliascntresetthe{rem}

\newaliascnt{ex}{thm}
\newtheorem{ex}[ex]{Example}
\aliascntresetthe{ex}

\newcommand{\sep}{\mathrm{sep}}
\newcommand{\img}{\operatorname{Im}}
\newcommand{\F}{\mathbb F}
\newcommand{\Z}{\mathbb Z}
\newcommand{\Q}{\mathbb Q}

\renewcommand{\O}{\mathcal O}

\newcommand{\Gal}{\operatorname{Gal}}
\newcommand{\Ker}{\operatorname{Ker}}
\newcommand{\Cor}{\operatorname{Cor}}

\newcommand{\Ubar}{\overline{U}}

\title[Galois symbols for products of elliptic curves]{Non-injective Galois symbols for products of elliptic curves over $p$-adic fields}
\author[T. Hiranouchi]{Toshiro Hiranouchi}
\address[T. Hiranouchi]{Department of Basic Sciences, Graduate School of Engineering,
Kyushu Institute of Technology, 1-1 Sensui-cho, Tobata-ku,
Kitakyushu-shi, Fukuoka 804-8550, Japan}
\email{hira@mns.kyutech.ac.jp}
\date{9 December 2026}
\begin{document}
\begin{abstract}
We give counterexamples to the injectivity of the Galois symbol map for products of elliptic curves over finite extensions of $\mathbb Q_p$: a self-product with good supersingular reduction and a product of two non-isogenous elliptic curves with good ordinary reduction.
As a consequence, the \'etale cycle map modulo the prime $p$ is not injective on the Albanese kernel.
\end{abstract}
\maketitle
\section{Introduction}
Let $F$ be a field and let $G_1,\ldots,G_r$ be semi-abelian varieties over $F$. Kato and Somekawa introduced the group $K(F;G_1,\ldots,G_r)$ as a generalization of the Milnor $K$-group of a field (\cite[Definition~1.2]{Som90}). It is generated by symbols $\{x_1,\ldots,x_r\}_{L/F}$ for finite extensions $L/F$ and $x_i\in G_i(L)$, subject to the projection formula and Weil reciprocity relations. In particular, 
\[
K(F;\overbrace{\mathbb G_m,\ldots,\mathbb G_m}^r)\simeq K_r^M(F)
\]
(\cite[Theorem~1.4]{Som90}).
For a positive integer $m$ invertible in $F$, let $G_i[m]$ be the Galois module of $m$-torsion points. Somekawa constructed the Galois symbol map (\cite[Proposition~1.5]{Som90})
\begin{equation}\label{eq:intro}
 s_m:K(F;G_1,\ldots,G_r)/m\to H^r(F,G_1[m]\otimes\cdots\otimes G_r[m]).
\end{equation}
Somekawa conjectured that $s_m$ is injective (\cite[Remark~1.7]{Som90}). 
For $G_i=\mathbb G_m$ this follows from the norm-residue isomorphism theorem (see \cite[Theorem~6.16]{Voe11} for prime coefficients). 
In general the conjecture fails: Spiess and Yamazaki gave a counterexample for the self-product of a torus over a $2$-dimensional local field (\cite[Section~2, Remark~8]{SY09}).

For a finite extension $K$ of $\mathbb Q_p$,
we recall some known cases of the injectivity of 
the Galois symbol map
\[
s_m\colon K(K;E_1,E_2)/m\to H^2(K,E_1[m]\otimes E_2[m])
\]
for two elliptic curves $E_1,E_2$ over $K$.
\begin{itemize}
\item If both $E_1$ and $E_2$ have good reduction,
then $K(K;E_1,E_2)/m=0$ for $(m,p)=1$
(\cite[Theorem~3.5]{RS00}).
In particular, the Galois symbol map $s_m$ is injective.

\item Raskind--Spiess state that $s_m$ is injective
if each $E_i$ has good ordinary or split
multiplicative reduction and $E_i[m]\subset E_i(K)$
for $i=1,2$
(\cite[Remark~4.5.8(b)]{RS00}).

\item For $p$ odd, Murre--Ramakrishnan in \cite[Theorem~A]{MR09} 
prove the injectivity of $s_p$ for $E = E_1=E_2$, 
where $E$ is an elliptic curve with good ordinary reduction. 

\item For $p$ odd, by \cite[Theorem~4.1]{Hir16}
(see also the erratum to that paper),
it is known that $s_{p^n}$ is injective if
$E_i[p^n]\subset E_i(K)$ for $i=1,2$,
each $E_i$ has good or split multiplicative
reduction, and at least one of them has
good ordinary or split multiplicative reduction.

\item If both $E_1$ and $E_2$ have good ordinary
reduction, Gazaki--Leal prove that there exists
a finite extension $L/K$ such that $s_{p^n}$
over $L$ is injective for every $n\ge 1$
(\cite[Theorem~1.4 and Corollary~3.16]{GL22}).
\end{itemize}
For an odd prime $p$, among pairs of elliptic curves with good
reduction not covered by the above results, we focus on the following two cases:
\begin{itemize}[label=$\circ$]
	\item Both curves have good supersingular reduction, or
	\item The curves are non-isogenous, both have good ordinary reduction,
and $E_i[p]\not\subset E_i(K)$ for at least one $i\in\{1,2\}$.
\end{itemize}
Write $\O_K$ for the ring of integers in $K$, $v_K$ for its normalized valuation, and put $e=v_K(p)$. 
Let $E$ be an elliptic curve over $K$ with good reduction. Fix a minimal Weierstrass equation of $E$ and use the formal parameter $t=-x/y$ at the origin (see \autoref{sec:formal}). Write the multiplication-by-$p$ series in this parameter as
\[
 [p](T)=pT+\sum_{j\ge2}c_jT^j\in\O_K[[T]],\qquad h=v_K(c_p).
\]
\begin{thm}\label{thm:main}
With the notation above, assume that $p$ is odd, $E$ has good supersingular reduction, $E[p^2]\subset E(K)$, and $e/(p+1)<h<e/2$.
Then the Galois symbol map
\[
 s_p:K(K;E,E)/p\to H^2(K,E[p]\otimes E[p])
\]
is not injective.
\end{thm}

For elliptic curves with good ordinary reduction, 
we give the following counterexample.
\begin{thm}\label{thm:ordinary}
There exist a finite extension $K$ of $\mathbb Q_5$ and two
non-isogenous elliptic curves $E_1,E_2$ over $K$ with good ordinary
reduction such that $E_1[5]\subset E_1(K)$, $E_2[5]\not\subset E_2(K)$,
and the Galois symbol map
\[
 s_5:K(K;E_1,E_2)/5\to H^2(K,E_1[5]\otimes E_2[5])
\]
is not injective.
\end{thm}

For elliptic curves $E_1,E_2$ over a finite extension $K$ of
$\mathbb Q_p$ with $p$ odd, put $X=E_1\times_K E_2$.
Let $T(X)=\Ker(CH_0(X)^0\xrightarrow{\operatorname{alb}_X}X(K))$
be the Albanese kernel, where $CH_0(X)^0$ is the kernel of the degree map.
By \cite[Corollary~2.4.1]{RS00} and \cite[Example~2.2]{Yam05}, we have
\[
 CH_0(X)\simeq\Z\oplus E_1(K)\oplus E_2(K)\oplus T(X),
 \qquad
 T(X)\simeq K(K;E_1,E_2).
\]
By \cite[Lemma~2.5 and the proof of Proposition~2.4]{Yam05},
the Galois symbol map $s_p$ and the \'etale cycle map $c_p$
fit into the commutative diagram
\[
 \vcenter{\xymatrix@C=7mm@R=8mm{
 K(K;E_1,E_2)/p\ar[r]^-{s_p}\ar@{^{(}->}[d]&
 H^2(K,E_1[p]\otimes E_2[p])\ar@{^{(}->}[d]\\
 CH_0(X)/p\ar[r]^-{c_p}&H^4_{\mathrm{et}}(X,\mu_p^{\otimes2}).
 }}
\]
Thus, if $s_p$ is not injective, neither is the restriction of $c_p$
to $T(X)/p$. This applies to both \autoref{thm:main} and \autoref{thm:ordinary}.

\subsection*{Notation}
For a field $F$, fix a separable closure $F^\sep$ and put $G_F=\Gal(F^\sep/F)$. Write $H^i(F,-)$ for Galois cohomology and $A/m=A/mA$ for an abelian group $A$. For a $G_F$-module $M$, write $M_{G_F}$ for its coinvariants. 
For a finite extension $K$ of $\mathbb Q_p$, we use the following notation:
\begin{itemize}
	\item $\O_K$: the ring of integers in $K$,
	\item $\mathfrak m_K$: the maximal ideal of $\mathcal O_K$,
	\item $\F_K = \mathcal O_K/\mathfrak m_K$: the residue field, and
	\item $v_K$: the normalized valuation. 
\end{itemize}
We write $M_2(A)$ for the ring of two-by-two matrices over a ring $A$.

\subsection*{Acknowledgements}
The author was supported by JSPS KAKENHI Grant Number 24K06672.

\section{Preliminaries}\label{sec:pre}
Throughout this section, let $K$ be a finite extension of $\mathbb Q_p$.

\subsection{Somekawa \texorpdfstring{$K$}{K}-groups}
Let $E_1,E_2$ be elliptic curves over $K$. We recall Somekawa's definition for two elliptic curves (\cite[Section~1]{Som90}). 
For a finite extension $L/K$, write $\operatorname{res}_{L/K}:E_i(K)\to E_i(L)$ and $N_{L/K}:E_i(L)\to E_i(K)$ for restriction and norm. The norm is the sum over the $K$-embeddings of $L$ into $K^\sep$.

The Somekawa $K$-group is the quotient
\begin{equation}\label{eq:some}
 K(K;E_1,E_2)=
 \left(\bigoplus_{L/K\ \mathrm{finite}}
 E_1(L)\otimes_\Z E_2(L)\right)/R,
\end{equation}
where the sum is over finite extensions in $K^\sep$ and $R$ is generated by the two kinds of relations below. 
We denote the class of $P\otimes Q$ by $\{P,Q\}_{L/K}$.
\begin{itemize}[label=$\circ$]
\item (\emph{Projection formula}) For a tower $K\subset L\subset L'$, we have
\begin{equation}\label{eq:pf}
\begin{aligned}
 \{N_{L'/L}P',Q\}_{L/K}
 &=\{P',\operatorname{res}_{L'/L}Q\}_{L'/K},\\
 \{P,N_{L'/L}Q'\}_{L/K}
 &=\{\operatorname{res}_{L'/L}P,Q'\}_{L'/K}
\end{aligned}
\end{equation}
for $P\in E_1(L)$, $Q\in E_2(L)$, $P'\in E_1(L')$, and $Q'\in E_2(L')$. 
These relations are imposed for every $K$-embedding $L\hookrightarrow L'$, with restriction and norm taken with respect to that embedding.

\item (\emph{Weil reciprocity})  
Let $C$ be a regular projective integral curve over $K$ 
with function field $K(C)$, 
$f\in K(C)^\times$ and $g_i\in E_i(K(C))$ for $i=1,2$. 
\begin{equation}\label{eq:wrab}
 \sum_{P\in C_0}\operatorname{ord}_P(f)
 \{g_1(P),g_2(P)\}_{\kappa(P)/K}=0,
\end{equation}
where $C_0$ is the set of closed points of $C$, 
$g_i(P)\in E_i(\kappa(P))$ is the specialization of $g_i$ at $P$
(for the precise definition, see \cite[Section~1]{Som90}, \cite[Definition~2.1.1]{RS00}).
\end{itemize}

For $m\ge 1$ write $E_i[m]$ for the kernel of multiplication by $m$ on $E_i(K^\sep)$, viewed as a $G_K$-module. For a finite extension $L/K$, the Kummer sequence of $E_i$ induces an injection
\[
 \delta_{m,L}^{E_i}:E_i(L)/m\to H^1(L,E_i[m]).
\]
The cup product and corestriction define the \emph{Galois symbol map}
\begin{equation}\label{eq:sym}
\begin{aligned}
 s_m:K(K;E_1,E_2)/m&\to H^2(K,E_1[m]\otimes E_2[m]),\\
 \{P,Q\}_{L/K}&\mapsto
 \Cor_{L/K}\bigl(\delta_{m,L}^{E_1}(P)\cup\delta_{m,L}^{E_2}(Q)\bigr).
\end{aligned}
\end{equation}
Here $P\in E_1(L)$ and $Q\in E_2(L)$, and the tensor product of torsion modules is over $\Z/m$. The well-definedness of \eqref{eq:sym} is proved in \cite[Proposition~1.5]{Som90}.

\subsection{Formal groups of elliptic curves}\label{sec:formal}
Let $E$ be an elliptic curve over $K$ with good reduction.
Fix a minimal Weierstrass equation and the formal parameter
$t=-x/y$ at the origin, with $t(0)=0$.
Write $\widehat E$ for the formal group over $\O_K$
associated with $E$
(\cite[Chapter~IV, Section~2]{Sil86}).
Let $\overline E$ be the reduction of $E$ over $\F_K$.
For a finite extension $L/K$, put
\[
 E_1(L)=\Ker(E(L)\to\overline E(\F_L)),
\]
where the map is reduction.
By \cite[Chapter~VII, Proposition~2.2]{Sil86},
the formal parameter induces an isomorphism
\[
 t:E_1(L)\xrightarrow{\simeq}\widehat E(\mathfrak m_L).
\]
If $E$ has good supersingular reduction, then
$\overline E[p](\overline{\F}_K)=0$, so
$E(L)[p^n]\subset E_1(L)$ for every $n\geq1$.
Write $\widehat E[p^n]=\widehat E(\mathfrak m_{K^\sep})[p^n]$.
If $E$ has good ordinary reduction, we have an exact sequence
\[
 0\to\widehat E[p^n]\to E[p^n]\to
 \overline E[p^n](\overline{\F}_K)\to0.
\]
Indeed, since $\widehat E$ has height one
(\cite[Chapter~V, Theorem~3.1(b)]{Sil86}), both $\widehat E[p^n]$ and
$\overline E[p^n](\overline{\F}_K)$ are cyclic of order $p^n$,
so the reduction map is surjective by counting orders.
In either case, multiplication by $p^n$ gives an exact sequence
\[
 0\to\widehat E[p^n]\to\widehat E(\mathfrak m_{K^\sep})
 \xrightarrow{[p^n]}\widehat E(\mathfrak m_{K^\sep})\to0.
\]
For the surjectivity, regard $P\in\widehat E(\mathfrak m_{K^\sep})$
as a point of $E(K^\sep)$ and take $Q\in E(K^\sep)$ with $[p^n]Q=P$.
Since $[p^n]\overline Q=0$, the surjectivity of reduction on
$p^n$-torsion (trivial in the supersingular case) gives
$R\in E[p^n]$ with $\overline R=\overline Q$.
Then $Q-R\in\widehat E(\mathfrak m_{K^\sep})$ and $[p^n](Q-R)=P$.
The connecting homomorphism of this exact sequence defines the
Kummer map for $\widehat E$.

Let $\psi:E\to E'$ be an isogeny of degree $p$ over $K$.
If $E$ has good ordinary (resp.\ supersingular) reduction,
then $E'$ also has good ordinary (resp.\ supersingular)
reduction (\cite[Lemma~3.2.1]{Kaw02}).
The induced homomorphism of formal groups is represented by
\begin{equation}\label{eq:psi}
 t'\circ\psi=\alpha_1t+\alpha_2t^2+\cdots
 \in\O_K[[t]],
\end{equation}
where $t'$ is the formal parameter of $E'$ for its
fixed minimal Weierstrass equation.

The isogeny $\psi$ extends to a finite flat isogeny of degree $p$
between the elliptic schemes over $\O_K$ associated with $E$ and $E'$.
Its restriction $\overline\psi:\overline E\to\overline E'$
to the special fibers is thus an isogeny of degree $p$.
By \cite[Section~3.2, preceding (3.1)]{Kaw02},
we have
\[
 \Ker(\overline\psi)(\overline{\F}_K)
 =\operatorname{red}(\Ker(\psi)),
\]
where $\operatorname{red}:E(K^{\sep})\to
\overline E(\overline{\F}_K)$ is the reduction map.
Thus, if $E$ has good supersingular reduction, or if
$E$ has good ordinary reduction and
$\Ker(\psi)\subset E_1(K)$, we have
\[
 \Ker(\overline\psi)(\overline{\F}_K)=\{0\}.
\]
Since $\deg(\overline\psi)=p$, the isogeny
$\overline\psi$ is purely inseparable
(\cite[Chapter~III, Theorem~4.10(a)]{Sil86}).
In the supersingular case, the same holds for
the isogeny induced by the dual of $\psi$
on the special fibers.

By \cite[Chapter~IV, Theorem~7.4]{Sil86},
the power series in \eqref{eq:psi} has height one
in these cases, that is,
\[
 \alpha_j\in\mathfrak m_K\quad(1\leq j<p),
 \qquad \alpha_p\in\O_K^\times.
\]

\subsection{Isogenies of degree \texorpdfstring{$p$}{p} and Kummer theory}\label{sec:kawachi}
Assume that $p$ is odd. Put $e=v_K(p)$ and $e_0=e/(p-1)$.
If $\mu_p\subset K$, write $\Ubar_K^r$ for the image of
$1+\mathfrak m_K^r$ in $K^\times/p$ for $r\ge1$.
Let $E$ have good reduction, let $J\subset E(K)[p]$ be a
subgroup of order $p$, and write $\psi:E\to E'=E/J$ for the quotient
isogeny and $\widehat\psi:E'\to E$ for its dual. The connecting
homomorphism associated with $\psi$ is denoted by
\[
 \delta_\psi:E'(K)/\psi E(K)\to H^1(K,J).
\]
Assume that $\mu_p\subset K$. An isomorphism $J\simeq\mu_p$
identifies $H^1(K,J)$ with $K^\times/p$.
We recall the following results of Kawachi, in the cases needed below.

\begin{lem}[{\cite{Kaw02}}]\label{lem:kawachi}
With the notation above:
\begin{enumerate}
\item If $E$ has good supersingular reduction, put
$d_J=v_K(t(P))$ for any $P\in J\smallsetminus\set{0}$.
Then $d_J$ is independent of $P$, and for the leading coefficient
$\alpha_1$ in \eqref{eq:psi} we have
\[
 v_K(\alpha_1)=(p-1)d_J,\qquad
 \img(\delta_\psi)=\Ubar_K^{p(e_0-d_J)+1}.
\]
\item If $E$ has good ordinary reduction and
$\widehat E[p]\subset\widehat E(\mathfrak m_K)$, then, under an
identification $\widehat E[p]\simeq\mu_p$, the Kummer map
\[
 \widehat E(\mathfrak m_K)/p\to H^1(K,\widehat E[p])\simeq K^\times/p
\]
has image $\Ubar_K^1$.
\end{enumerate}
\end{lem}
\begin{proof}
(i) Since $E$ has good supersingular reduction, the homomorphism
of formal groups induced by $\psi$ has height one by
\autoref{sec:formal}. Moreover, $J\subset E_1(K)$.
Thus \cite[Lemma~2.1.3]{Kaw02} gives
\[
 v_K(t(P))=\frac{v_K(\alpha_1)}{p-1}
 \qquad(P\in J\smallsetminus\set{0}).
\]
The assertion on $\img(\delta_\psi)$ follows from
\cite[Theorem~3.2.6(2)]{Kaw02}.

(ii) Since $E$ has good ordinary reduction, the endomorphism
$[p]:\widehat E\to\widehat E$ has height one
(\cite[Chapter~V, Theorem~3.1(b)]{Sil86}).
Its kernel is $\widehat E[p]$, which is rational over $K$ by
assumption, and its leading coefficient is $p$.
Hence \cite[Corollary~2.1.7]{Kaw02} applies to $[p]$ with
$t=v_K(p)/(p-1)=e_0$ in the notation of \cite{Kaw02}, and gives
\[
 \img\bigl(\widehat E(\mathfrak m_K)/p\to
 H^1(K,\widehat E[p])\bigr)
 =\Ubar_K^{1+p(e_0-t)}=\Ubar_K^1
\]
under the identification $H^1(K,\widehat E[p])\simeq K^\times/p$.
\end{proof}

We now apply \autoref{lem:kawachi}(i) to the Kummer map
associated with multiplication by $p$.
Assume that $E$ has good supersingular reduction and $E[p]\subset E(K)$.
In particular, $\mu_p\subset K$ by the Weil pairing.
Write $\delta_{p,K}^E:E(K)/p\to H^1(K,E[p])$ and
$\delta_{\widehat\psi}:E(K)/\widehat\psi E'(K)\to
H^1(K,\Ker(\widehat\psi))$ for the connecting homomorphisms
associated with $[p]$ and $\widehat\psi$, respectively.

\begin{prop}\label{prop:proj}
Choose an isomorphism $J\simeq\mu_p$ and a surjection $\chi_J:E[p]\to\mu_p$ with kernel $J$. With the above notation,
\begin{equation}\label{eq:proj}
 \chi_{J*}\img(\delta_{p,K}^{E})=\Ubar^{pd_J+1}_K.
\end{equation}
Here we identify $H^1(K,\mu_p)$ with $K^\times/p$. Identifying $H^1(K,J)$ with its image in $H^1(K,E[p])$ via the inclusion, one has
\begin{equation}\label{eq:pure}
 \img(\delta_{p,K}^E)\cap H^1(K,J)=\Ubar^{pe_0-pd_J+1}_K
\end{equation}
under $H^1(K,J)\simeq K^\times/p$.
\end{prop}
\begin{proof}
By \cite[Lemma~3.2.1]{Kaw02}, $E'$ also has good supersingular reduction.
Put $J'=\Ker(\widehat\psi)=\psi(E[p])$.
Since $E[p]\subset E(K)$, we have $J'\subset E'(K)$.
Thus \autoref{lem:kawachi}(i) applies to both isogenies. Put $d_{J'}=v_K(t'(P'))$ for any
$P'\in J'\smallsetminus\set{0}$. Write the linear coefficients
of the series for $\psi$ and $\widehat\psi$ as $\alpha_1$ and
$\alpha_1'$, respectively. By \autoref{lem:kawachi}(i),
$v_K(\alpha_1)=(p-1)d_J$ and $v_K(\alpha_1')=(p-1)d_{J'}$.
Since $\widehat\psi\circ\psi=[p]$, we have
$\alpha_1\alpha_1'=p$, hence $d_{J'}=e_0-d_J$.

Under the identifications $J\simeq\mu_p$ and $J'\simeq\mu_p$, \autoref{lem:kawachi}(i) gives
\[
\begin{aligned}
 \img(\delta_\psi)&=\Ubar^{p(e_0-d_J)+1}_K,\\
 \img(\delta_{\widehat\psi})&=\Ubar^{p(e_0-d_{J'})+1}_K=\Ubar^{pd_J+1}_K.
\end{aligned}
\]
The isomorphism $E[p]/J\xrightarrow{\simeq}J'$ induced by $\psi$ identifies $\chi_J$ with $\psi|_{E[p]}$ followed by an isomorphism $J'\simeq\mu_p$. 
By the naturality of the connecting homomorphisms for $\widehat\psi\circ \psi=[p]$, the composite $\chi_{J*}\delta_{p,K}^E$ is the quotient map $E(K)/p\twoheadrightarrow E(K)/\widehat\psi E'(K)$ followed by $\delta_{\widehat\psi}$ under this identification. Hence \eqref{eq:proj} follows.

The exact sequence $0\to J\to E[p]\to J'\to0$ splits as Galois modules, so $H^1(K,J)\to H^1(K,E[p])$ is injective. The Kummer sequences for $\psi$ and $[p]$ give
\[
\begin{aligned}
 \img(\delta_\psi)&=\Ker\bigl(H^1(K,J)\to H^1(K,E)\bigr),\\
 \img(\delta_{p,K}^E)&=\Ker\bigl(H^1(K,E[p])\to H^1(K,E)\bigr).
\end{aligned}
\]
The map in the first line is the restriction of the map in the second line. Thus $\img(\delta_{p,K}^E)\cap H^1(K,J)=\img(\delta_\psi)$, proving \eqref{eq:pure}.
\end{proof}

\section{Hilbert symbols and Galois symbols}\label{sec:local}
Throughout this section, $p$ is an odd prime and $K$ is a finite extension of $\mathbb Q_p$. 
Write $e=v_K(p)$ and $e_0=e/(p-1)$. 
Let $E$ be an elliptic curve over $K$.

\subsection{The Hilbert symbol}
Suppose that $\mu_{p^n}\subset K$ for $n=1$ or $2$. Choose a primitive $p^n$-th root of unity $\zeta_{p^n}$ in $K$, with $\zeta_p=\zeta_{p^2}^p$ if $n=2$. The Kummer sequence of $\mathbb G_m$ and Hilbert's Theorem 90 identify $H^2(K,\mu_{p^n})$ with Brauer group $\operatorname{Br}(K)[p^n]$. The local invariant isomorphism $\operatorname{inv}_K:\operatorname{Br}(K)\to\mathbb Q/\Z$ induces the isomorphism
\[
 \operatorname{inv}_{p^n,K}:H^2(K,\mu_{p^n})\xrightarrow{\simeq}\Z/p^n,
\]
where $\operatorname{inv}_{p^n,K}(\xi)=a\bmod p^n$ if $\operatorname{inv}_K(\xi)=a/p^n\bmod\Z$. We use the additive Hilbert symbol
\[
 (-,-)_{p^n,K}:K^\times/p^n\times K^\times/p^n\to\Z/p^n.
\]
More precisely, it is the cup product of the images of $x,y\in K^\times/p^n$ under $K^\times/p^n\to H^1(K,\mu_{p^n})$ followed by the map $\mu_{p^n}\otimes\mu_{p^n}\to\mu_{p^n}$ sending $\zeta_{p^n}\otimes\zeta_{p^n}$ to $\zeta_{p^n}$, and the map $\operatorname{inv}_{p^n,K}$. This pairing is alternating and perfect. It is compatible with reduction of coefficients: writing $\overline x,\overline y$ for the images in $K^\times/p$ of $x,y\in K^\times/p^2$, we have
\begin{equation}\label{eq:hilbred}
 (x,y)_{p^2,K}\bmod p=(\overline x,\overline y)_{p,K}.
\end{equation}

We recall the following results. These are precisely the facts about higher unit groups needed below.
\begin{lem}[{\cite[Lemma~3.1 and Lemma~3.4]{Hir16}}]\label{lem:units}
Assume that $\mu_p\subset K$.
\begin{enumerate}
\item If $1\le r<pe_0$ and $p\nmid r$, then $\Ubar^r_K/\Ubar^{r+1}_K\simeq \F_K$.
\item If $r,s\ge1$, at least one of $r,s$ is prime to $p$, and $r+s>pe_0$, then $(\Ubar^r_K,\Ubar^s_K)_{p,K}=0$.
\end{enumerate}
\end{lem}

\subsection{The map \texorpdfstring{$s_{p^n}$}{s(p raised to n)} in matrix form}\label{sec:four}
We assume $E[p^2]\subset E(K)$. Fix a basis $(T_1,T_2)$ of $E[p^2]$ over $\Z/p^2$. Write $e_m$ for the Weil pairing. By its nondegeneracy, the character $e_{p^2}(T_1,-)$ has order $p^2$. Since the pairing is alternating, the image of this character is generated by $e_{p^2}(T_1,T_2)$, which is therefore a primitive $p^2$-th root of unity in $K$. We take
\[
 \zeta_{p^2}=e_{p^2}(T_1,T_2),\qquad
 \zeta_p=\zeta_{p^2}^p.
\]
By the compatibility of the Weil pairings (\cite[Chapter~III, Section~8]{Sil86}), we have $e_p(pT_1,pT_2)=e_{p^2}(T_1,T_2)^p=\zeta_p$. We use these roots of unity to define the Hilbert symbols. For $n=1,2$, use $(p^{2-n}T_1,p^{2-n}T_2)$ as a basis of $E[p^n]$ and identify each basis vector with $\zeta_{p^n}$ in the corresponding factor of $\mu_{p^n}^{\oplus2}$. 
This identification gives 
\[
\delta_{p^n,K}^E\colon E(K)/p^n \hookrightarrow H^1(K,E[p^n]) \simeq H^1(K,\mu_{p^n})^{\oplus 2} \simeq (K^\times/p^n)^{\oplus 2}. 
\]
We write
\[
 \delta_{p^n,K}^E(P)=(P_1,P_2)\in(K^\times/p^n)^{\oplus2}
\]
for the value at $P\in E(K)$. For $i=1,2$, write
\[
 \operatorname{pr}_i:(K^\times/p^n)^{\oplus2}\to K^\times/p^n
\]
for the projection onto the $i$-th factor, so that $P_i=\operatorname{pr}_i(\delta_{p^n,K}^E(P))$. 
For finite extensions of $K$ we use the same bases and roots of unity. 
For $i,j=1,2$, the tensor $p^{2-n}T_i\otimes p^{2-n}T_j$ generates a direct summand of $E[p^n]\otimes E[p^n]$ isomorphic to $\mu_{p^n}$, via the map sending this generator to $\zeta_{p^n}$. Thus the four summands, indexed by $(i,j)$, give isomorphisms
\begin{equation}\label{eq:matrixid}
 H^2(K,E[p^n]\otimes E[p^n])
 \xrightarrow{\simeq}\bigoplus_{i,j=1}^2 H^2(K,\mu_{p^n})
 \xrightarrow{\simeq}M_2(\Z/p^n).
\end{equation}
The last isomorphism applies $\operatorname{inv}_{p^n,K}$ to each of the four components and uses the result as the $(i,j)$-entry of a matrix. Under \eqref{eq:matrixid}, the image of a symbol $\{P,Q\}_{K/K}$ is given by
\begin{equation}\label{eq:matrix}
 s_{p^n}(\{P,Q\}_{K/K})=
 \begin{pmatrix}
 (P_1,Q_1)_{p^n,K}&(P_1,Q_2)_{p^n,K}\\
 (P_2,Q_1)_{p^n,K}&(P_2,Q_2)_{p^n,K}
 \end{pmatrix}
\end{equation}
by \eqref{eq:sym} and the definition of the Hilbert symbol (see also \cite[Section~3]{HH13}). 
For a finite extension $L/K$, we have $\operatorname{inv}_{p^n,K}\circ\Cor_{L/K}=\operatorname{inv}_{p^n,L}$ on $H^2(L,\mu_{p^n})$. Thus $s_{p^n}(\{P,Q\}_{L/K})$ is given by the same matrix with the Hilbert symbols computed over $L$. 
The image of $s_{p^n}$ is generated by all these matrices.

\begin{lem}\label{lem:selfdual}
For $(A_1,A_2)\in(K^\times/p^n)^{\oplus2}$, 
$(A_1,A_2)\in\img(\delta_{p^n,K}^E)$ if and only if 
 $(A_1,Q_2)_{p^n,K}= (A_2,Q_1)_{p^n,K}$
for  all $Q\in E(K)$ with $\delta_{p^n,K}^E(Q) = (Q_1,Q_2)$.
In particular, the matrix in \eqref{eq:matrix} is symmetric. 
\end{lem}
\begin{proof}
	Write $e_{p^n}:E[p^n]\otimes E[p^n]\to\mu_{p^n}$ for the Weil pairing. The Tate pairing is the composite
\begin{equation}\label{eq:tatepair}
\begin{aligned}
 H^1(K,E[p^n])\times H^1(K,E[p^n])
 &\xrightarrow{\cup} H^2(K,E[p^n]\otimes E[p^n])\\
 &\xrightarrow{(e_{p^n})_*} H^2(K,\mu_{p^n})
 \xrightarrow{\operatorname{inv}_{p^n,K}}\Z/p^n,
\end{aligned}
\end{equation}
where $\operatorname{inv}_{p^n,K}$ is the normalized local invariant as above. 
Denote the pairing by $\langle-,-\rangle_{p^n,K}$. 
By local Tate duality (\cite[Proposition~2.2 and Lemma~2.4]{Fis03}, applied to $[p^n]$ and its dual $[p^n]$), 
this pairing is perfect and
\begin{equation}\label{eq:tateorth}
\begin{aligned}
 \img(\delta_{p^n,K}^E)
 &=\img(\delta_{p^n,K}^E)^\perp\\
 &=\Set{\xi\in H^1(K,E[p^n]) |
 \langle\xi,\delta_{p^n,K}^E(Q)\rangle_{p^n,K}=0
 \text{ for all }Q\in E(K)}.
\end{aligned}
\end{equation}
Identify $H^1(K,E[p^n])$ with $(K^\times/p^n)^{\oplus2}$ as above.
Since $e_{p^n}(p^{2-n}T_1,p^{2-n}T_2)=\zeta_{p^n}$ and the Weil pairing is alternating, we have
\begin{equation}\label{eq:tatehilbert}
 \langle(A_1,A_2),(B_1,B_2)\rangle_{p^n,K}
 =(A_1,B_2)_{p^n,K}-(A_2,B_1)_{p^n,K}.
\end{equation}
The first assertion follows from \eqref{eq:tateorth} and \eqref{eq:tatehilbert}.
Taking $(A_1,A_2)=(P_1,P_2)$ proves the symmetry of \eqref{eq:matrix}.
\end{proof}


The coefficient map $[p]\otimes[p]$ on $E[p^2]\otimes E[p^2]$ gives the commutative diagram
\begin{equation}\label{eq:red}
\vcenter{\xymatrix@C=7mm@R=8mm{
 K(K;E,E)/p^2\ar[r]^-{s_{p^2}}\ar@{->>}[d]&M_2(\Z/p^2)\ar[d]^{\bmod p}\\
 K(K;E,E)/p\ar[r]^-{s_p}&M_2(\F_p).
 }}
\end{equation}
For a finite extension $L/K$, one has $[p]_*\delta_{p^2,L}^E(P)=\delta_{p,L}^E(P)$ for $P\in E(L)$. 
Together with \eqref{eq:hilbred} and the compatibility of corestriction with the coefficient map $[p]\otimes[p]$, this proves the commutativity of \eqref{eq:red} on every symbol $\{P,Q\}_{L/K}$.

Let $E'$ be any elliptic curve over $K$. For $n=1,2$, write $\delta_{p^n,K}^{E'}:E'(K)/p^n\to H^1(K,E'[p^n])$ for the connecting homomorphism. The inclusion $i:E'[p]\to E'[p^2]$ induces $i_*:H^1(K,E'[p])\to H^1(K,E'[p^2])$. We have
\begin{equation}\label{eq:inclkum}
 i_*^{-1}\bigl(\img(\delta_{p^2,K}^{E'})\bigr)
 =\img(\delta_{p,K}^{E'}).
\end{equation}
Indeed, the long exact sequences for $[p^n]$ give
\[
 \img(\delta_{p^n,K}^{E'})
 =\Ker\bigl(H^1(K,E'[p^n])\to H^1(K,E')\bigr)\qquad(n=1,2).
\]
Since the map $H^1(K,E'[p])\to H^1(K,E')$ factors as $i_*$ followed by $H^1(K,E'[p^2])\to H^1(K,E')$, \eqref{eq:inclkum} follows. 

\Needspace{10\baselineskip}
\section{The case of supersingular reduction}\label{sec:proof}
Throughout this section, let $p$ be an odd prime and $K$ a finite extension of $\mathbb Q_p$. Put $e=v_K(p)$ and $e_0=e/(p-1)$. 
Let $E$ be an elliptic curve over $K$ with good supersingular reduction. 
The multiplication-by-$p$ series of the formal group $\widehat E$ is 
\[
[p](T)=pT+\sum_{j\ge2}c_jT^j\in\O_K[[T]]
\] 
(cf.~\cite[Chapter~IV, Section~2]{Sil86}).
We assume the following conditions: 
\begin{itemize}
\item $E[p^2]\subset E(K)$, 
\item 
Let $h=v_K(c_p)$, where $c_p$ is the coefficient of $T^p$ in $[p](T)$. 
The following inequality holds:
\begin{equation}\label{eq:h}
 \frac{e}{p+1}<h<\frac e2.
\end{equation}
\end{itemize}


\subsection{The canonical subgroup}\label{sec:can}
Extend $v_K$ to $K^\sep$, with the same normalization as on $K$. 
For a nonzero $P\in E[p]$, the value $t(P)$ of the formal parameter belongs to the maximal ideal of the ring of integers of a finite extension of $K$ over which $P$ is defined (see \autoref{sec:formal}). In particular, $v_K(t(P))>0$.

Since $h<pe/(p+1)$ by \eqref{eq:h}, Katz--Lubin's theorem (\cite[Theorem~3.5(i)]{HH13}) gives a canonical subgroup $H\subset E[p]$ of order $p$. Put
\[
 a=\frac{e-h}{p-1},\qquad b=\frac{h}{p(p-1)}.
\]
By the same theorem, $v_K(t(P))=a$ for $P\in H\smallsetminus\set{0}$ and $v_K(t(P))=b$ for $P\in E[p]\smallsetminus H$. 

Put $E'=E/H$, write $\phi:E\to E'$ for the quotient isogeny and $\widehat\phi:E'\to E$ for its dual. By \autoref{sec:formal}, $E'$ also has good supersingular reduction. Let $t'=-x'/y'$ be the formal parameter of $E'$ corresponding to its fixed minimal Weierstrass equation. Write the multiplication-by-$p$ series of $\widehat{E}'$ as
\[
 [p]_{E'}(T)=pT+\sum_{j\ge2}c'_jT^j\in\O_K[[T]],\qquad h'=v_K(c'_p).
\]
Since $e/(p+1)<h<pe/(p+1)$, \cite[Theorem~3.5(i)(c)]{HH13} applied to the quotient by $H$ gives $h'=e-h$ and the canonical subgroup of $E'$ is
\[
 H'=\phi(E[p])=\Ker(\widehat\phi).
\]
The last equality follows from $\widehat\phi\circ \phi=[p]$ and the fact that both groups have order $p$. Since $h'=e-h<pe/(p+1)$, we may apply \cite[Theorem~3.5(i)]{HH13} to $E'$ as well. For each nonzero $P'\in E'[p]$, the value $t'(P')$ has positive valuation by good supersingular reduction, as above. We obtain $v_K(t'(P'))=(e-h')/(p-1)=pb$ for $P'\in H'\smallsetminus\{0\}$ and $v_K(t'(P'))=h'/(p(p-1))=a/p$ for $P'\in E'[p]\smallsetminus H'$. We summarize these values in two tables:
\[
\begin{array}{c|c}
 P\in E[p]&v_K(t(P))\\ \hline
 H\smallsetminus\{0\}&a\\
 E[p]\smallsetminus H&b
\end{array}
\qquad
\begin{array}{c|c}
 P'\in E'[p]&v_K(t'(P'))\\ \hline
 H'\smallsetminus\{0\}&pb\\
 E'[p]\smallsetminus H'&a/p
\end{array}
\]
In particular, $a,b$ are positive integers since $E[p]\subset E(K)$. We have
\begin{equation}\label{eq:ineq}
 e_0=a+pb,\qquad pb<a<p^2b,\qquad b\ge1.
\end{equation}
Indeed, by $h<e/2$, we have 
\[
a - pb = \frac{e}{p-1}- \frac{2h}{p-1} >0.
\]
By $h>e/(p+1)$, 
\[
p^2b-a=\frac{(p+1)h-e}{p-1}>0.
\]
For a finite extension $L/K$ with ramification index $e(L/K)$, we have $v_L(t(P))=e(L/K)v_K(t(P))$ and $v_L(t'(P'))=e(L/K)v_K(t'(P'))$ for the points defined over $L$, and $e_0(L)=e(L/K)e_0$.

Choose a basis $(T_1,T_2)$ of $E[p^2]$ with $pT_1$ generating $H$. Then $\phi(T_1),\phi(pT_2)\in E'[p]$, since $\phi(pT_1)=0$ and $p^2T_2=0$. They form a basis of $E'[p]$. Indeed, if $c_1\phi(T_1)+c_2\phi(pT_2)=0$ for integers $0\le c_1,c_2<p$, then $c_1T_1+c_2pT_2\in H$. Multiplying by $p$ gives $c_1pT_1=0$, hence $c_1=0$. The independence of $pT_1,pT_2$ then gives $c_2=0$. Both basis elements are $K$-rational, so $E'[p]\subset E'(K)$. We have $H'=\langle\phi(pT_2)\rangle$ and $\langle\phi(T_1)\rangle\ne H'$. In particular, $a/p$ is also an integer.

As in \autoref{sec:four}, take $\zeta_{p^2}=e_{p^2}(T_1,T_2)$ and $\zeta_p=\zeta_{p^2}^p$. For $n=1,2$, we use the following isomorphism of $G_K$-modules:
\[
 E[p^n]\xrightarrow{\simeq}\mu_{p^n}^{\oplus2};\  
 ip^{2-n}T_1+jp^{2-n}T_2\mapsto(\zeta_{p^n}^i,\zeta_{p^n}^j)
\]
for $i,j\in\Z/p^n$. For every finite extension $L/K$, the induced isomorphisms on cohomology, together with the Kummer isomorphism, give
\[
 H^1(L,E[p^n])\simeq(L^\times/p^n)^{\oplus2},\qquad
 H^2(L,E[p^n]\otimes E[p^n])\simeq M_2(\Z/p^n),
\]
where the second isomorphism is \eqref{eq:matrixid}. We use these identifications throughout the rest of this section, with the same bases and roots of unity for every $L/K$.
For $E'$ we use the basis $(\phi(T_1),\phi(pT_2))$ of $E'[p]$ and the isomorphism
\[
 E'[p]\xrightarrow{\simeq}\mu_p^{\oplus2};\ 
 i\phi(T_1)+j\phi(pT_2)\mapsto(\zeta_p^i,\zeta_p^j)
\]
for $i,j\in\Z/p$. This gives $H^1(L,E'[p])\simeq(L^\times/p)^{\oplus2}$ for every finite extension $L/K$. 

\subsection{Comparison of the orders of the images}\label{sec:modp2}
Let $L/K$ be a finite extension. Put $J=\langle pT_2\rangle$. Since $H=\langle pT_1\rangle$, the two coordinate maps of $E[p]\simeq\mu_p^{\oplus 2}$ are the surjections
\[
\begin{aligned}
 \chi_J:E[p]&\to\mu_p;\quad  ipT_1+jpT_2\mapsto\zeta_p^i,\\
 \chi_H:E[p]&\to\mu_p;\quad ipT_1+jpT_2\mapsto\zeta_p^j
\end{aligned}
\]
for $i,j\in\Z/p$. Their kernels are $J$ and $H$, respectively. Under the identifications of \autoref{sec:four} and the Kummer isomorphism $H^1(L,\mu_p)\simeq L^\times/p$, the induced maps $\chi_{J*},\chi_{H*}$ are the projections $\operatorname{pr}_1,\operatorname{pr}_2$, respectively. Thus, for $\delta_{p,L}^E(P)=(P_1,P_2)$,
\[
 P_1=\chi_{J*}\delta_{p,L}^E(P),\qquad
 P_2=\chi_{H*}\delta_{p,L}^E(P).
\]
Since $pT_2\notin H$ and $pT_1\in H\smallsetminus\set{0}$, the values computed in \autoref{sec:can} give
\[
\begin{aligned}
 d_J&=v_L(t(pT_2))=e(L/K)b,\\
 d_H&=v_L(t(pT_1))=e(L/K)a.
\end{aligned}
\]
Applying \eqref{eq:proj} to $J$ and $H$ over $L$, respectively, we obtain
\begin{equation}\label{eq:projs}
\begin{aligned}
 \operatorname{pr}_1\img(\delta_{p,L}^E)&=\Ubar^{pe(L/K)b+1}_L,\\
 \operatorname{pr}_2\img(\delta_{p,L}^E)&=\Ubar^{pe(L/K)a+1}_L.
\end{aligned}
\end{equation}

\begin{prop}\label{prop:modp}
We have
\begin{equation}\label{eq:imagep}
 \img(s_p)=
 \Set{\begin{pmatrix}x&y\\y&0\end{pmatrix} | x,y\in\F_p}.
\end{equation}
\end{prop}
\begin{proof}
Put 
\[
M := \Set{\begin{pmatrix}x&y\\y&0\end{pmatrix} | x,y\in\F_p}.
\]
By \autoref{lem:selfdual}, 
\[
 s_{p}(\{P,Q\}_{L/K})=
 \begin{pmatrix}
 (P_1,Q_1)_{p,L}&(P_1,Q_2)_{p,L}\\
 (P_2,Q_1)_{p,L}&(P_2,Q_2)_{p,L}
 \end{pmatrix}
\]
is symmetric. 
Its lower right entry is 
$(P_2,Q_2)_{p,L} =0$ by \autoref{lem:units}(ii) and \eqref{eq:projs}, since $2(pe(L/K)a+1)>pe_0(L)$ by \eqref{eq:ineq}. 
Since the symbols over finite extensions $L/K$ generate $K(K;E,E)/p$, this proves the inclusion 
$\img(s_p) \subset M$.

To prove the reverse inclusion, recall that
$H=\braket{pT_1}$ and $J=\braket{pT_2}$.
Under the identification
$H^1(K,E[p])\simeq(K^\times/p)^{\oplus2}$,
the inclusions $H,J\hookrightarrow E[p]$ induce
the maps
\[
\begin{aligned}
 H^1(K,H)\simeq K^\times/p
 &\to (K^\times/p)^{\oplus2};\quad A\mapsto(A,1),\\
 H^1(K,J)\simeq K^\times/p
 &\to (K^\times/p)^{\oplus2};\quad A\mapsto(1,A).
\end{aligned}
\]
Since $d_H=a$ and $d_J=b$, applying \eqref{eq:pure}
to $H$ and $J$, respectively, gives
\begin{equation}\label{eq:ImU}
\begin{aligned}
 \img(\delta_{p,K}^E)\cap H^1(K,H)
 &=\Ubar^{pe_0-pa+1}_K,\\
 \img(\delta_{p,K}^E)\cap H^1(K,J)
 &=\Ubar^{pe_0-pb+1}_K.
\end{aligned}
\end{equation}
By \eqref{eq:ineq}, we have
$1\le pe_0-pa+1=p^2b+1<pe_0$, with
$p\nmid(p^2b+1)$, and $pe_0-pa+1<pe_0-pb+1$.
Thus, by \autoref{lem:units}(i), we can take
\[
 A\in\Ubar^{pe_0-pa+1}_K
 \smallsetminus\Ubar^{pe_0-pb+1}_K.
\]
Then $(A,1)\in\img(\delta_{p,K}^E)$ but
$(1,A)\notin\img(\delta_{p,K}^E)$.
By \autoref{lem:selfdual}, there exists $Q\in E(K)$ 
with $\delta_{p,K}^E(Q) = (Q_1,Q_2)$ 
such that $(A,Q_1)_{p,K}\neq 0$.
Taking $P\in E(K)$ with
$\delta_{p,K}^E(P)=(A,1)$, we obtain
\[
 s_p(\{P,Q\}_{K/K})=
 \begin{pmatrix}
 (A,Q_1)_{p,K}&0\\
 0&0
 \end{pmatrix}.
\]
This implies
\[
\begin{pmatrix}
 1 & 0\\ 0 & 0
\end{pmatrix} \in \img(s_p).
\]

Next, 
we suppose that $(P_1,Q_2)_{p,K}=0$ for all
$P,Q\in E(K)$ with $\delta_{p,K}^E(P) = (P_1,P_2), \delta_{p,K}^E(Q) = (Q_1,Q_2)$.
For every
$P\in E(K)$ with  $\delta_{p,K}^E(P) = (P_1,P_2)$, 
consider $(P_1,1) \in (K^\times/p)^{\oplus 2}$. 
We have 
$(P_1,Q_2)_{p,K} = (1,Q_1)_{p,K} = 0$ 
for all $Q\in E(K)$. 
By \autoref{lem:selfdual}, 
$(P_1,1)\in\img(\delta_{p,K}^E)$.
Since $(P_1,1)$ is the image of
$P_1\in H^1(K,H)\simeq K^\times/p$
under the map induced by $H\hookrightarrow E[p]$,
\eqref{eq:ImU} gives
\[
 P_1\in \img(\delta_{p,K}^E)\cap H^1(K,H)
 =\Ubar^{pe_0-pa+1}_K.
\]
Since $\mathrm{pr}_1\img(\delta_{p,K}^E) = \set{P_1 | P\in E(K)}=\Ubar^{pb+1}_K$
by \eqref{eq:projs}, we obtain
\[
 \Ubar^{pb+1}_K
 \subseteq\Ubar^{pe_0-pa+1}_K
 =\Ubar^{p^2b+1}_K.
\]
This contradicts \autoref{lem:units}(i), since
$1\le pb+1<p^2b+1<pe_0$ and $p\nmid(pb+1)$.
Hence there exist $P,Q\in E(K)$ such that
$(P_1,Q_2)_{p,K}\ne0$. 
Multiplying $s_p(\{P,Q\}_{K/K})$ by $(P_1,Q_2)_{p,K}^{-1}$, we obtain
\[
 \begin{pmatrix}x&1\\1&0\end{pmatrix} \in \img(s_p)
 \qquad\text{for some }x\in\F_p.
\]
This matrix and $\left(\begin{smallmatrix}1&0\\0&0\end{smallmatrix}\right)$ span $M$, proving the reverse inclusion.
\end{proof}


\begin{prop}\label{prop:order}
We have
\begin{equation}\label{eq:order}
 \#\img(s_{p^2})> \bigl(\#\img(s_p)\bigr)^2.
\end{equation}
\end{prop}
\begin{proof}
By \eqref{eq:red} and the surjection $K(K;E,E)/p^2\to K(K;E,E)/p$, reduction of matrix entries induces a surjection $r:\img(s_{p^2})\to \img(s_p)$. Thus we have an exact sequence
\[
 0\to\Ker(r)\to \img(s_{p^2})\xrightarrow{r} \img(s_p)\to0.
\]
The injection $M_2(\F_p)\to M_2(\Z/p^2)$ given by $\overline X\mapsto pX$, for any lift $X$ of $\overline X$, induces an isomorphism $\img(s_p)\xrightarrow{\simeq}p\img(s_{p^2})$ by the surjectivity of $r$. Since $p\img(s_{p^2})\subseteq\Ker(r)$, we obtain
\[
 \#\img(s_{p^2})=\#\Ker(r)\cdot\#\img(s_p)
 \ge (\#\img(s_p))^2.
\]
It remains to prove that $p\img(s_{p^2})\subsetneq\Ker(r)$. 

Suppose that $p\img(s_{p^2})=\Ker(r)$. 
For a matrix $X=(X_{ij})_{1\le i,j\le2}\in\img(s_{p^2})$,
we have $X_{22}\in p(\Z/p^2)$ by \autoref{prop:modp}.
Define a homomorphism
\[
 \lambda:\img(s_{p^2})\to\F_p,\qquad X\mapsto X_{22}/p.
\]
For $X=(X_{ij})\in \img(s_{p^2})$, one has $\lambda(pX)=0$, since $X_{22}\in p(\Z/p^2)$. Thus $\lambda$ vanishes on $\Ker(r)=p\img(s_{p^2})$ and factors through $r$, giving an $\F_p$-linear map $\overline\lambda:\img(s_p)\to\F_p$ with $\lambda=\overline\lambda\circ r$.

By \autoref{prop:modp}, there exist $u,v\in\F_p$ such that
\[
 \overline\lambda\left(\begin{pmatrix}x&y\\y&0\end{pmatrix}\right)
 =ux+vy.
\]
Since $\lambda=\overline\lambda\circ r$,  every $X=(X_{ij})\in \img(s_{p^2})$ satisfies
\[
X_{22}/p = \lambda(X) = \overline{\lambda}\circ r (X) = 
u\overline{X}_{11} + v\overline{X}_{12} \quad \text{in }\F_p,
\]
where $\overline{X}_{ij} \in \Z/p$ is the reduction of $X_{ij}$. Consequently,  
\[
 X_{22}=puX_{11}+pvX_{12}\qquad\text{in }\Z/p^2.
\]
For $P,Q\in E(K)$, write $(P_1,P_2)=\delta_{p^2,K}^E(P)$ and $(Q_1,Q_2)=\delta_{p^2,K}^E(Q)$. Taking $X=s_{p^2}(\{P,Q\}_{K/K})$ and applying \eqref{eq:matrix}, we obtain
\begin{equation}\label{eq:relation}
 (P_2,Q_2)_{p^2,K}=pu(P_1,Q_1)_{p^2,K}+pv(P_1,Q_2)_{p^2,K}.
\end{equation}
Here $pu,pv$ are well-defined in $\Z/p^2$, so the powers $P_1^{pu}$ and $P_1^{pv}$ in $K^\times/p^2$ are well-defined. Fix $P\in E(K)$. By the bilinearity of the Hilbert symbol and \eqref{eq:relation}, for every $Q\in E(K)$ we have
\[
 (P_2/P_1^{pv},Q_2)_{p^2,K}-(P_1^{pu},Q_1)_{p^2,K}=0.
\]
By \autoref{lem:selfdual},
\[
 (P_2/P_1^{pv},P_1^{pu})\in\img(\delta_{p^2,K}^E).
\]
Consider the homomorphism $\phi_*:H^1(K,E[p^2])\to H^1(K,E'[p^2])$. By naturality of the connecting homomorphisms,
\[
 \phi_*(P_2/P_1^{pv},P_1^{pu})\in\img(\delta_{p^2,K}^{E'}).
\]
Let $i:E'[p]\to E'[p^2]$ be the inclusion. For $\overline P_1,\overline P_2\in K^\times/p$ denoting the reductions of $P_1,P_2\in K^\times/p^2$, we have
\begin{equation}\label{eq:i}	
 \phi_*(P_2/P_1^{pv},P_1^{pu})=i_*(\overline P_2,\overline P_1^u).
\end{equation}
Indeed, let $\chi_{P_1},\chi_{P_2}:G_K\to\Z/p^2$
be the characters corresponding to $P_1,P_2$
under the Kummer isomorphism
$K^\times/p^2\simeq H^1(K,\mu_{p^2}) =\operatorname{Hom}(G_K,\mu_{p^2})$
and the isomorphism $\mu_{p^2}\simeq\Z/p^2$
given by $\zeta_{p^2}$.
Let $\rho:\Z/p^2\to\Z/p$ be the reduction map
and put $\overline{\chi}_{P_j}=\rho\circ\chi_{P_j}$
for $j=1,2$.
Since $\zeta_p=\zeta_{p^2}^p$, the character
$\overline{\chi}_{P_j}$ corresponds to
$\overline P_j\in K^\times/p$.
For $r\in\Z/p^2$ and $R\in E'[p]$, we have
\[
 r\cdot i(R)=i(\rho(r)\cdot R).
\]
Since $\phi(T_1),\phi(pT_2)\in E'[p]$,
we have $i(\phi(T_1)) = \phi(T_1), i(\phi(pT_2)) = p\phi(T_2)$ in $E'[p^2]$. 
The cocycle representing the class 
$(P_2/P_1^{pv},P_1^{pu}) \in H^1(K,E[p^2])$ is 
\[
G_K \ni \tau \mapsto \bigl(\chi_{P_2}(\tau)-pv\chi_{P_1}(\tau)\bigr)T_1+pu\chi_{P_1}(\tau)T_2.
\]
By $p\phi(T_1)=0$, 
the cocycle representing 
$\phi_*(P_2/P_1^{pv},P_1^{pu}) \in H^1(K,E'[p^2])$ 
is 
\[
\begin{aligned}
 \tau \mapsto &(\chi_{P_2}(\tau)-pv\chi_{P_1}(\tau))\phi(T_1)
 +pu\chi_{P_1}(\tau)\phi(T_2)\\
 & = \chi_{P_2}(\tau)\phi(T_1)
 +up\chi_{P_1}(\tau)\phi(T_2)\\
 &=i\bigl(
 \overline{\chi}_{P_2}(\tau)\phi(T_1)
 +u\overline{\chi}_{P_1}(\tau)\phi(pT_2)
 \bigr) \quad \mbox{in $E'[p^2]$}. 
\end{aligned}
\]
With respect to the basis $(\phi(T_1),\phi(pT_2))$
of $E'[p]$ and the primitive root $\zeta_p$,
the cocycle inside $i$ represents
$(\overline P_2,\overline P_1^u)\in H^1(K,E'[p])$.
This proves the equality \eqref{eq:i}.


Applying \eqref{eq:inclkum}, we obtain
\[
 (\overline P_2,\overline P_1^u)\in\img(\delta_{p,K}^{E'}).
\]
Since $(\overline P_1,\overline P_2)=\delta_{p,K}^E(P\bmod p)$ for every $P\in E(K)$, this gives
\begin{equation}\label{eq:transfer}
 (\operatorname{pr}_2,\operatorname{pr}_1^u)
 \bigl(\img(\delta_{p,K}^E)\bigr)\subseteq\img(\delta_{p,K}^{E'}).
\end{equation}
Here $(\operatorname{pr}_2,\operatorname{pr}_1^u)$ denotes the map $(x,y)\mapsto(y,x^u)$ on $(K^\times/p)^{\oplus2}$. 

Write $J'=\langle\phi(T_1)\rangle$. With respect to the ordered basis $(\phi(T_1),\phi(pT_2))$ of $E'[p]$, the second coordinate map is
\[
 \chi_{J'}\colon E'[p]\to\mu_p,\qquad
 c_1\phi(T_1)+c_2\phi(pT_2)\mapsto\zeta_p^{c_2}
 \quad(c_1,c_2\in\F_p).
\]
Since $\zeta_p$ has order $p$, a point lies in $\Ker(\chi_{J'})$ exactly when $c_2=0$. Thus $\Ker(\chi_{J'})=J'$. Under the identification $H^1(K,E'[p])\simeq(K^\times/p)^{\oplus2}$, the induced map $\chi_{J'*}$ is $\operatorname{pr}_2$. Since $J'\ne H'$, we have $d_{J'}=a/p$. Applying \eqref{eq:proj} and \eqref{eq:pure} to $E'$ and $J'$ gives
\[
\begin{aligned}
 \operatorname{pr}_2\img(\delta_{p,K}^{E'})&=\Ubar^{a+1}_K,\\
 \operatorname{pr}_1\bigl(\img(\delta_{p,K}^{E'})\cap\Ker(\operatorname{pr}_2)\bigr)
 &=\Ubar^{pe_0-a+1}_K.
\end{aligned}
\]
Applying $\operatorname{pr}_2$ to \eqref{eq:transfer}, we obtain by \eqref{eq:projs}
\[
 (\Ubar^{pb+1}_K)^u\subseteq\Ubar^{a+1}_K.
\]
Since $pb<a$, $1\le pb+1<pe_0$, and $p\nmid(pb+1)$, \autoref{lem:units}(i) gives $\Ubar^{pb+1}_K\supsetneq\Ubar^{a+1}_K$. If $u\ne0$, the $u$-th power map is an automorphism of $\Ubar^{pb+1}_K$, so $(\Ubar^{pb+1}_K)^u=\Ubar^{pb+1}_K$, a contradiction. Hence $u=0$.

Thus \eqref{eq:transfer} gives (with $1$ denoting the constant map to the identity element)
\[
 (\operatorname{pr}_2,1)\bigl(\img(\delta_{p,K}^E)\bigr)
 \subseteq\img(\delta_{p,K}^{E'})\cap\Ker(\operatorname{pr}_2).
\]
Applying $\operatorname{pr}_1$ and using \eqref{eq:projs}, we obtain
\[
 \Ubar^{pa+1}_K\subseteq\Ubar^{pe_0-a+1}_K.
\]
Since $(pe_0-a+1)-(pa+1)=p^2b-a>0$, $1\le pa+1<pe_0$, and $p\nmid(pa+1)$, this contradicts \autoref{lem:units}(i).

Therefore $p\img(s_{p^2})\subsetneq\Ker(r)$, which proves \eqref{eq:order}.
\end{proof}

\Needspace{10\baselineskip}
\begin{proof}[Proof of \autoref{thm:main}]
Suppose that $s_p$ is injective. The sequence
\[
 K(K;E,E)/p\xrightarrow{p}K(K;E,E)/p^2\to K(K;E,E)/p\to0
\]
is exact. Since $\#(K(K;E,E)/p)=\#\img(s_p)<\infty$, it follows that
\[
\begin{aligned}
 \#\img(s_{p^2})&\le\#(K(K;E,E)/p^2)\\
 &\le\bigl(\#(K(K;E,E)/p)\bigr)^2\\
 &=\bigl(\#\img(s_p)\bigr)^2.
\end{aligned}
\]
This contradicts \autoref{prop:order}.
\end{proof}

\begin{ex}\label{ex:p=5}
	Let $p=5$, take $\pi$ with $\pi^3=p$, and let $E$ be given by $y^2=x^3+\pi x+1$ over $\mathbb Q_p(\pi)$. Its discriminant is $-16(4\pi^3+27)$, a unit, and the reduction is $y^2=x^3+1$ over $\F_5$. 
	The reduction is supersingular since the coefficient of $x^4$ in
\[
 (x^3+1)^2=x^6+2x^3+1
\]
is zero (\cite[Chapter~V, Theorem~4.1(a)]{Sil86}).

We calculate $h$ using the formal parameter $t=-x/y$ of the given minimal Weierstrass equation. 
Since $y=-x/t$, the Weierstrass equation gives
\[
 x=t^{-2}-\pi/x-1/x^2.
\]
Since $x$ has a pole of order two at the origin, this equality first gives $x=t^{-2}+O(t^2)$. Thus $1/x=t^2+O(t^6)$ and $1/x^2=t^4+O(t^8)$, where $O(t^r)$ denotes terms of degree at least $r$. Substituting again, we obtain
\[
 x=t^{-2}-\pi t^2-t^4+O(t^6).
\]
Since $y=-x/t$, the invariant differential is
\[
 \frac{dx}{2y}=(1+2\pi t^4+O(t^6))\,dt.
\]
The formal logarithm $\log_E(t)$ is the termwise integral of this invariant differential with zero constant term (\cite[Chapter~IV, Sections~4--5]{Sil86}). Thus $\log_E(t)=t+(2\pi/5)t^5+O(t^7)$.
Write
\[
 [5](t)=5t+c_2t^2+c_3t^3+c_4t^4+c_5t^5+O(t^6).
\]
We have
\begin{align*}
 \log_E([5](t))
 &= [5](t)+\frac{2\pi}{5}([5](t))^5+O(t^6)\\
 &=5t+c_2t^2+c_3t^3+c_4t^4
   +\left(c_5+\frac{2\pi}{5}5^5\right)t^5+O(t^6).
\end{align*}
Using $\log_E([5](t))=5\log_E(t)$ and comparing coefficients, we obtain $c_2=c_3=c_4=0$ and $c_5=2\pi(1-5^4)$. Hence
\[
 [5](t)=5t+2\pi(1-5^4)t^5+O(t^6).
\]
Take $K=\mathbb Q_5(\pi,E[25])$. Since $2(1-5^4)\in\O_K^\times$ and $\pi^3=5$, the normalized valuation on $K$ gives $h=v_K(\pi)=e/3$, which satisfies \eqref{eq:h}. The group $E[p^2]$ is rational over $K$ by construction. Thus $E$ satisfies the assumptions of \autoref{thm:main}. Both $s_5$ and the cycle map $c_5$ for $E\times_K E$ are not injective by \autoref{thm:main} and the comparison with the cycle map in the introduction.
\end{ex}

\section{The case of ordinary reduction}\label{sec:ordinary}

Let $p$ be an odd prime, $K$ a finite extension of $\mathbb Q_p$
containing $\mu_{p^2}$, and $E_1,E_2$ elliptic curves over $K$
with good ordinary reduction.

\subsection{The image of the Galois symbol map modulo \texorpdfstring{$p^2$}{p squared}}

As in \autoref{sec:formal}, we identify
$\widehat E_i(\mathfrak m_L)$ with
$\Ker(E_i(L)\to\overline E_i(\F_L))$ for every finite extension $L/K$.
By \autoref{sec:formal}, for $n\ge1$ we have an exact sequence of
$G_K$-modules
\[
 0\to\widehat E_i[p^n]\to E_i[p^n]\to
 \overline E_i[p^n](\overline{\F}_K)\to0,
\]
where $\widehat E_i[p^n]$ and $\overline E_i[p^n](\overline{\F}_K)$
are cyclic of order $p^n$.

\begin{lem}\label{lem:ordimage}
We have
\begin{equation}\label{eq:ordimage}
 \img\bigl(H^2(K,\widehat E_1[p^2]\otimes\widehat E_2[p^2])
 \to H^2(K,E_1[p^2]\otimes E_2[p^2])\bigr)
 \subset \img(s_{p^2}).
\end{equation}
\end{lem}
\begin{proof}
Take a finite extension $L/K$ such that $E_i[p^2]\subset E_i(L)$
for $i=1,2$. For $n=1,2$, write
\[
 \delta_{p^n,L}^{\widehat E_i}:
 \widehat E_i(\mathfrak m_L)/p^n\to H^1(L,\widehat E_i[p^n])
 \simeq L^\times/p^n
\]
for the Kummer map, where we choose compatible isomorphisms
$\widehat E_i[p^n]\simeq\mu_{p^n}$ over $L$.
By \autoref{lem:kawachi}(ii), the image for $n=1$ is $\Ubar_L^1$.
Since $2\le pv_L(p)/(p-1)$, \cite[Lemma~3.4(ii)]{Hir16} gives
$(\Ubar_L^1,\Ubar_L^1)_{p,L}\ne0$.
We may therefore choose $P_i\in\widehat E_i(\mathfrak m_L)$
such that
\[
 \bigl(\delta_{p,L}^{\widehat E_1}(P_1),
       \delta_{p,L}^{\widehat E_2}(P_2)\bigr)_{p,L}\ne0.
\]
By the commutative diagram
\[
\xymatrix{
 \widehat E_i(\mathfrak m_L)/p^2
 \ar[r]^-{\delta_{p^2,L}^{\widehat E_i}}
 \ar[d]
 & H^1(L,\widehat E_i[p^2])\ar[d]^{[p]_*}\\
 \widehat E_i(\mathfrak m_L)/p
 \ar[r]^-{\delta_{p,L}^{\widehat E_i}}
 & H^1(L,\widehat E_i[p]),
}
\]
and \eqref{eq:hilbred}, the element
\[
 \delta_{p^2,L}^{\widehat E_1}(P_1)\cup
 \delta_{p^2,L}^{\widehat E_2}(P_2)
\]
generates
$H^2(L,\widehat E_1[p^2]\otimes\widehat E_2[p^2])
\simeq\Z/p^2$.

By local Tate duality, the corestriction map
\[
 H^2(L,\widehat E_1[p^2]\otimes\widehat E_2[p^2])
 \to H^2(K,\widehat E_1[p^2]\otimes\widehat E_2[p^2])
\]
is surjective, since the dual restriction map on $H^0$
is injective.

For each $i=1,2$, the inclusions
$\widehat E_i(\mathfrak m_L)\hookrightarrow E_i(L)$
and $\widehat E_i[p^2]\hookrightarrow E_i[p^2]$
induce a commutative diagram
\[
\xymatrix{
 \widehat E_i(\mathfrak m_L)/p^2
 \ar[r]^-{\delta_{p^2,L}^{\widehat E_i}}\ar[d]
 & H^1(L,\widehat E_i[p^2])\ar[d]\\
 E_i(L)/p^2
 \ar[r]^-{\delta_{p^2,L}^{E_i}}
 & H^1(L,E_i[p^2]).
}
\]
Thus, by the compatibility of cup products with the
homomorphisms of coefficient modules, the image of
\[
 \operatorname{Cor}_{L/K}\bigl(
 \delta_{p^2,L}^{\widehat E_1}(P_1)\cup
 \delta_{p^2,L}^{\widehat E_2}(P_2)\bigr)
\]
in $H^2(K,E_1[p^2]\otimes E_2[p^2])$ is
\[
 \operatorname{Cor}_{L/K}\bigl(
 \delta_{p^2,L}^{E_1}(P_1)\cup
 \delta_{p^2,L}^{E_2}(P_2)\bigr)
 =s_{p^2}(\{P_1,P_2\}_{L/K}).
\]
This proves \eqref{eq:ordimage}.
\end{proof}

\subsection{Non-injectivity of the Galois symbol map}\label{sec:ordexample}

We prove \autoref{thm:ordinary} using the elliptic curves
\[
 E_1:y^2+xy+y=x^3+x^2+1,\qquad
 E_2:y^2+xy+y=x^3-x^2-7x+8
\]
over $\mathbb Q$ with LMFDB labels
\href{https://www.lmfdb.org/EllipticCurve/Q/38/b/2}{38.b2} and
\href{https://www.lmfdb.org/EllipticCurve/Q/359/a/1}{359.a1},
respectively. By \cite{lmfdb}, both curves have good reduction at $5$,
and
\[
 a_i:=5+1-\#\overline E_i(\F_5),\qquad a_1=-4,\quad a_2=1.
\]
Thus $\#\overline E_1(\F_5)=10$ and $\#\overline E_2(\F_5)=5$.
In particular, both reductions are ordinary and
$\overline E_i[5](\overline{\F}_5)=\overline E_i(\F_5)[5]\simeq\Z/5$.
Reduction and the Weil pairing therefore give exact sequences of
$G_{\mathbb Q_5}$-modules
\begin{equation}\label{eq:ordfive}
 0\to\mu_5\to E_i[5]\to\Z/5\to0.
\end{equation}

\medskip
\noindent\emph{The action on $E_i[5]$.}
Put $K_0=\mathbb Q_5(\mu_{25})$.
By \cite[38.b2]{lmfdb}, $E_1(\mathbb Q)[5]\simeq\Z/5$.
Since $\mu_5(\mathbb Q_5)=\{1\}$, this subgroup maps isomorphically
onto the quotient in \eqref{eq:ordfive} for $i=1$.
Hence the sequence splits and $E_1[5]\subset E_1(K_0)$.

We show that $E_2[5]\not\subset E_2(K_0)$.
Let $\mathcal E_2$ be the N\'eron model of $E_2$ over $\Z_5$.
Since $E_2$ has good reduction, $\mathcal E_2$ is an elliptic curve
over $\Z_5$. By the first diagram in the proof of
\cite[Lemma~3.1]{DW08} with $W=\Z_5$, we have
\[
 0\to\widehat E_2(5\Z/25)
 \to\mathcal E_2(\Z/25)
 \to\overline E_2(\F_5)\to0.
\]
Since $(5\Z/25)^2=0$, the group law on
$\widehat E_2(5\Z/25)$ is addition, so
$\widehat E_2(5\Z/25)\simeq 5\Z/25\simeq\Z/5$.
Thus
\[
 \#\mathcal E_2(\Z/25)
 =5\cdot\#\overline E_2(\F_5)=25.
\]
For $P=(2,-1)\in E_2(\mathbb Q)\subset E_2(\Q_5)
=\mathcal E_2(\Z_5)$, the group law gives
\[
 2P=(3,-5),\qquad 3P=(8,16).
\]
Thus $2P\ne-3P$ modulo $25$, so the image of $P$ in $\mathcal E_2(\Z/25)$
has order $25$. Hence $\mathcal E_2(\Z/25)\simeq\Z/25$ has $5$-rank one.
Applying \cite[Lemma~3.1]{DW08} with $d=1$, we obtain
$E_2(\mathbb Q_5)[5]=0$.

If $E_2[5]\subset E_2(K_0)$, the action would factor through the
cyclic group $\Gal(K_0/\mathbb Q_5)\simeq(\Z/25)^\times$.
By \eqref{eq:ordfive}, a generator would have $1$ as an eigenvalue
on $E_2[5]$. A corresponding eigenvector would then be fixed by
$G_{\mathbb Q_5}$, contradicting $E_2(\mathbb Q_5)[5]=0$.

\medskip
\noindent\emph{Construction of $K$.}
Put $L=K_0(E_1[25],E_2[25])$. We choose $\sigma\in\Gal(L/K_0)$
acting on $\F_L$ by $x\mapsto x^5$ and nontrivially on $E_2[5]$.
Indeed, $\F_{K_0}=\F_5$ since $K_0/\mathbb Q_5$ is totally ramified.
The lifts of $x\mapsto x^5$ generate $\Gal(L/K_0)$: they form a
coset of the inertia group and their common image generates
$\Gal(\F_L/\F_5)$. Thus some lift acts nontrivially on $E_2[5]$.

Put $K=L^{\langle\sigma\rangle}$. Then $E_1[5]\subset E_1(K)$
and $E_2[5]\not\subset E_2(K)$. Since $\sigma$ acts on $\F_L$
by $x\mapsto x^5$ and fixes $\F_K$ pointwise, we have
$\F_5\subset \F_K\subset \F_L^{\langle\sigma\rangle}=\F_5$,
hence $\F_K=\F_5$. The curves are not isogenous over $K$,
as their reductions have different numbers of $\F_5$-rational points.

\medskip
\noindent\emph{The action on $E_i[25]$.}
Let $\phi_i$ be the Frobenius endomorphism of $\overline E_i$
given by $(x,y)\mapsto(x^5,y^5)$.
For a prime $l\ne5$, the characteristic polynomial of $\phi_i$ on
$T_l\overline E_i$ is $X^2-a_iX+5$ by
\cite[Chapter~V, Proposition~2.3]{Sil86}, since $\deg(\phi_i)=5$
and $\deg(1-\phi_i)=\#\overline E_i(\F_5)$.
Applying the Cayley--Hamilton theorem on the $l$-adic Tate module $T_l\overline E_i$
and using the injectivity of
$\operatorname{End}(\overline E_i)\to
 \operatorname{End}_{\Z_l}(T_l\overline E_i)$
(\cite[Chapter~III, Theorem~7.4]{Sil86}), we obtain
\[
 \phi_i^2-[a_i]\phi_i+[5]=0
 \quad\text{in }\operatorname{End}(\overline E_i).
\]
On the cyclic group $\overline E_i[25](\overline{\F}_5)$ of order
$25$, $\phi_i$ acts by a unit $d_i$ satisfying $d_i^2-a_id_i+5=0$.
Thus $d_i\equiv a_i\equiv1\pmod5$, and $d_i=a_i-5d_i^{-1}=a_i-5$
in $\Z/25$. Hence $d_1=16$ and $d_2=21$.

Since $\overline{\sigma P}=\phi_i(\overline P) = d_i \overline{P}$ for $P\in E_i[25]$,
$\sigma$ acts on $E_i[25]/\widehat E_i[25]$ by $d_i$.
As $\mu_{25}\subset K$, the Weil pairing gives determinant $1$.
Take a basis $(\widehat T_i,T_i)$ of $E_i[25]$ with
$\widehat E_i[25]=\langle\widehat T_i\rangle$. 
Since $\widehat{E}_i[25]$ is a $G_K$-submodule, we have 
$\sigma \widehat{T}_i = c_i \widehat{T}_i$ for some $c_i \in (\Z/25)^\times$. 
By $\sigma \overline{T}_i = d_i \overline{T}_i$, 
we have $\sigma T_i = u_i \widehat{T}_i + d_iT_i$ for some $u_i \in \Z/25$. 
Since the determinant of the action of $\sigma$ is $1$,
we have $c_id_i=1$ in $\Z/25$.
Thus the matrix of $\sigma$ with respect to $(\widehat T_i,T_i)$ is
$\left(\begin{smallmatrix}d_i^{-1}&u_i\\0&d_i\end{smallmatrix}\right)$.
With respect to the basis $(5\widehat T_i,5T_i)$ of $E_i[5]$,
the matrix of $\sigma$ is the reduction of this matrix modulo $5$.
Since $d_i\equiv1\pmod5$ and $\sigma$ acts trivially on $E_1[5]$
and nontrivially on $E_2[5]$, we have
\[
 u_1\in5\Z/25,\qquad u_2\in(\Z/25)^\times.
\]

Replacing $T_1$ by $T_1+c\widehat T_1$ changes $u_1$ to
$u_1+(11-16)c=u_1-5c$, which we may take to be zero.
Replacing $\widehat T_2$ by $u_2\widehat T_2$,
we may also assume that $u_2=1$.
Thus, with respect to the resulting bases
$(\widehat T_i,T_i)$, the matrices $A_i$ representing
the action of $\sigma$ on $E_i[25]$ are given by
\begin{equation}\label{eq:ordmat}
 A_1=\begin{pmatrix}11&0\\0&16\end{pmatrix},\qquad
 A_2=\begin{pmatrix}6&1\\0&21\end{pmatrix}
 \quad\text{over }\Z/25.
\end{equation}

\medskip
\noindent\emph{Vanishing of $s_5$.}
By \eqref{eq:ordmat}, $\sigma$ has order $5$ both on $E_2[5]$
and on $E_1[25]/\widehat E_1[25]$, where it acts by $16$.
Since $\Gal(L/K)=\langle\sigma\rangle$, the two actions have the same
kernel $\langle\sigma^5\rangle$. The latter action is unramified
by reduction. Hence $K(E_1[5],E_2[5])=K(E_2[5])$ is an unramified
extension of $K$ of degree $5$. Together with \eqref{eq:ordfive}
and $\mu_5\subset K$, this gives $s_5=0$ by
\cite[Proposition~3.15]{GL22}.

\medskip
\noindent\emph{Nonvanishing of $s_{25}$.}
Fix a primitive $25$th root of unity in $K$. 
For finite $G_K$-modules
$M$ killed by $25$, local Tate duality gives a functorial isomorphism
$H^2(K,M)\simeq M_{G_K}$, since both groups have dual
$\operatorname{Hom}_{G_K}(M,\mu_{25})$.
Under these isomorphisms, the map on the left of \eqref{eq:ordimage}
for $p=5$ is identified with
\[
 (\widehat E_1[25]\otimes\widehat E_2[25])_{G_K}
 \to (E_1[25]\otimes E_2[25])_{G_K}.
\]
Its image is generated by
$[\widehat T_1\otimes\widehat T_2]$ in $(E_1[25]\otimes E_2[25])_{G_K}$.
By \autoref{lem:ordimage}, 
it suffices to show that
\[
 [\widehat T_1\otimes\widehat T_2]\ne0
 \quad\text{in}\quad
 (E_1[25]\otimes E_2[25])_{G_K}.
\]
For this purpose, we construct a $G_K$-invariant
bilinear map
\[
 \beta:E_1[25]\times E_2[25]\to\Z/25
\]
such that $\beta(\widehat T_1,\widehat T_2)\ne0$.
With respect to the bases $(\widehat T_i,T_i)$
in \eqref{eq:ordmat}, define
\[
 \beta(x,y)=x^TBy,\qquad
 B=\begin{pmatrix}5&-1\\0&0\end{pmatrix}.
\]
Since
\[
 A_1^TBA_2=
 \begin{pmatrix}330&-176\\0&0\end{pmatrix}
 =B\quad\text{in }M_2(\Z/25),
\]
we have $\beta(\sigma x,\sigma y)=\beta(x,y)$.
As $\Gal(L/K)=\langle\sigma\rangle$,
the map $\beta$ is $G_K$-invariant and hence
induces a homomorphism
\[
 (E_1[25]\otimes E_2[25])_{G_K}\to\Z/25
\]
sending $[\widehat T_1\otimes\widehat T_2]$
to $5\ne0$.
This proves that $[\widehat T_1 \otimes \widehat T_2]\neq 0$ and hence $s_{25}\ne0$.
%

If $s_5$ were injective, its vanishing would imply that
$K(K;E_1,E_2)$ is $5$-divisible and hence $25$-divisible,
contradicting $s_{25}\ne0$. This proves \autoref{thm:ordinary}.

\subsection*{AI disclosure}
ChatGPT (OpenAI) suggested that the self-product considered here might give
a counterexample to Somekawa's conjecture and proposed a proof using recent
results on Galois representations of elliptic curves.
The author developed an alternative proof using Kawachi's results
\cite{Kaw02} to compare the orders of the images of $s_p$ and $s_{p^2}$.
ChatGPT also assisted in checking the proofs and preparing the manuscript.
The author takes full responsibility for the mathematical content of the paper.

\end{document}